\documentclass[11pt]{article}

\usepackage[letterpaper, margin=1in]{geometry}
\usepackage{amsmath,amssymb,mathrsfs}
\usepackage{booktabs}
\usepackage{placeins}
\usepackage{microtype}
\usepackage[amsmath,thmmarks]{ntheorem}
\usepackage{xcolor}
\usepackage[numbers,square,comma,sort&compress]{natbib}
\usepackage[colorlinks=true,linkcolor=red,citecolor=darkgreen,urlcolor=blue]{hyperref}
\definecolor{darkgreen}{rgb}{0,0.45,0}

\newcommand{\Le}{\leqslant}
\newcommand{\Ge}{\geqslant}
\newcommand{\N}{\mathbb{N}}
\newcommand{\Z}{\mathbb{Z}}
\newcommand{\Q}{\mathbb{Q}}

\newcommand{\F}{\mathbb{F}}
\newcommand{\Fac}{\operatorname{Fac}}
\newcommand{\RS}{\operatorname{RS}}
\newcommand{\BS}{\operatorname{BS}}
\newcommand{\rk}{\operatorname{rank}}
\newcommand{\rhoab}{\rho^{\mathrm{ab}}}
\newcommand{\ind}[1]{\mathbf{1}_{\{#1\}}}
\newcommand{\norm}[1]{\lVert #1 \rVert}

\numberwithin{equation}{section}

\allowdisplaybreaks
\theorempreskip{0.8\baselineskip}
\theorempostskip{0.6\baselineskip}
\theoremstyle{plain}
\newtheorem{theorem}{Theorem}

\newtheorem{proposition}{Proposition}

\theoremstyle{plain}
\theorembodyfont{\normalfont}
\newtheorem{definition}{Definition}

\theoremstyle{plain}
\theoremheaderfont{\itshape}
\theorembodyfont{\normalfont}
\newtheorem{remark}{Remark}

\theoremstyle{nonumberplain}
\theoremheaderfont{\itshape}
\theorembodyfont{\normalfont}
\theoremseparator{.}
\theoremsymbol{\ensuremath{\square}}
\newtheorem{proof}{Proof}

\title{Abelian and Factor Complexity of Meta-Automatic Sequences via Ruler Words}
\author{Yubo Ding}
\date{}

\begin{document}

\maketitle

\begin{abstract}
In the balanced setting, every non-periodic binary-balanced sequence satisfies $\rhoab(2m+1)=2$ and $\rhoab(2m)=3$, while base-$3$ binary sequences of constant aligned block sum~$2$ have $3$-automatic abelian complexity in $\{1, 2, 3\}$. For the arithmetic-progression balanced family $\mathcal{M}_2^{(m)}$ ($m \Ge 2$), we express $\rhoab$ via a carry-transducer difference set: this establishes $m$-automaticity for all $m$, yields closed-form values under full residue coverage, and classifies the three-level values $\{113, 121, 129\}$ at $m = 8$ along single-digit multiples $q = c \cdot 8^e$. Once balance is dropped, modulo-$2$ reductions of meta-regular Stern sequences exhibit unbounded $2$-regular abelian complexities of logarithmic or Fibonacci growth, while a $9$-state non-balanced base-$4$ rule displays exponential empirical $2$-kernel growth. We also generalize $\mathcal{M}_2^{(m)}$ to arbitrary Lucas companion matrices and steps~$d$ via $m$-adic ruler words, and obtain closed-form factor complexities without \texttt{Walnut} for Campbell and Cloitre's remaining base-$4$ specializations $a_{24}, a_{25}, a_{16}, a_{21}$.
\end{abstract}



\section{Introduction}

\citet{CampbellCloitre2026} introduced $q$-meta-automatic sequences by inserting nested index lookups inside base-$q$ divide-and-conquer recurrences over finite alphabets, analyzing the base-$4$ balanced sequences $\mathcal{M}_1$ (\texttt{A392736}) and $\mathcal{M}_2$ (\texttt{A391614}) of the OEIS \citep{SloaneOEIS} via \texttt{Walnut} \citep{Shallit2022} and tabulating $25$ specializations. Subsequent work \citep{Ding2026} proved that all strictly contractive finite-alphabet nested recurrences are $q$-automatic and that strictly contractive linear modulo-$m$-feedback $k$-meta-regular recurrences are $k$-regular, together with non-automatic and non-regular examples once power scaling or contraction is relaxed. The same paper determined the factor complexity of $\mathcal{M}_1$ and the arithmetic-progression (AP) balanced family $\mathcal{M}_2^{(m)}$ ($m \Ge 2$) via $m$-adic ruler words, and computed exact $2$-kernel ranks $\rk_2(a_m) = 2\psi(m)$ and joint spectral radii for Stern-type mod-$m$-feedback recurrences.

Meanwhile, \citet{AlloucheRampersadRigoShallitStipulanti2026} showed that even ordinary $k$-automatic sequences can fail to have $k$-regular abelian complexity, in contrast to the bounded abelian complexities of Thue--Morse and minimal balanced subshifts \citep{RichommeSaariZamboni2011}. Together with the $25$-sequence base-$4$ classification and the higher-modulus construction $\mathcal{M}_2^{(m)}$, this leaves three natural combinatorial questions: what values and regularity properties the abelian complexity $\rhoab_a(n)$ takes across balanced, non-balanced, and mod-$2$ Stern sequences; how $\mathcal{M}_2^{(m)}$ extends from Fibonacci to general $2 \times 2$ companion matrices $A_{P,Q} = \bigl(\begin{smallmatrix} 0 & 1 \\ -Q & P \end{smallmatrix}\bigr)$ modulo~$m$ and arbitrary steps $d \in \Z/m\Z$ (including $\gcd(d,m) > 1$); and whether the remaining pairs $a_{24}, a_{25}$ and $a_{16}, a_{21}$ in Campbell and Cloitre's base-$4$ table admit elementary closed-form factor complexity proofs without \texttt{Walnut}.

In Section~\ref{sec:abelian_bal}, we show that balance forces bounded automatic abelian complexity: every non-periodic binary-balanced sequence has $\rhoab(2m+1)=2$ and $\rhoab(2m)=3$, and every $3$-automatic binary sequence of constant aligned block sum~$2$ (encompassing all $90$ base-$3$ binary-balanced sequences classified in \citet{Ding2026}) has $3$-automatic abelian complexity in $\{1, 2, 3\}$ (Proposition~\ref{thm:sum_bal_ab}). For the AP-balanced family $\mathcal{M}_2^{(m)}$ ($m \Ge 2$), we express $\rhoab_{\mathcal{M}_2^{(m)}}(qm+r)$ through a carry-transducer difference set $\Delta_m(q) \subseteq \Z/m\Z$ (Theorem~\ref{thm:m2m_ab}). This proves $m$-automaticity for all $m \Ge 2$, yields $\rhoab(qm) = 1 + m\lfloor m^2/4\rfloor$ under full coverage, and explains the defect at $m = 8$ along single-digit multiples $q = c \cdot 8^e$ through a position-dependent coset shift giving the three values $\{113, 121, 129\}$. In Section~\ref{sec:unbounded_ab}, removing balance produces unbounded $2$-regular abelian complexity (Theorem~\ref{thm:unbounded_ab}): the parity sequence $\bar{w}_3 = w_3 \bmod 2$ has $\rk_2(\rhoab_{\bar{w}_3}) = 4$ and logarithmic envelope $\lfloor e/2 \rfloor + 2$, whereas the prototype Stern parity $\bar{a}_2 = a_2 \bmod 2$ has $\rk_2(\rhoab_{\bar{a}_2}) = 5$, $\rhoab_{\bar{a}_2}(2^e) = F_{e+2} + 1$, and joint spectral radius $\varphi$; we also record rank~$5$ for the dual Stern parity sequence $\bar{b}_2 := b_2 \bmod 2$ and exponential $2$-kernel growth $1, 3, 7, 15, 31$ for a $9$-state non-balanced base-$4$ rule~$\nu$ defined in Section~\ref{sec:unbounded_ab}.

Section~\ref{sec:lucas} develops the four-parameter Lucas companion-matrix family $\mathcal{M}_{P,Q,d}^{(m)}$ ($\gcd(Q,m)=1$, arbitrary step $d$) and proves $(m/\gcd(d,m))^2$ minimal DFAO states, an explicit Lucas digit sum, and two-slope factor complexity via $m$-adic ruler reductions (Theorem~\ref{thm:lucas_ap}). Section~\ref{sec:base4_rest} determines the exact piecewise-linear factor complexities of $a_{24}$ and $a_{25}$ via dyadic-shell ruler perturbations (Theorem~\ref{thm:c24_25}) and of the remaining non-abelian $S_4$ pair $a_{16}, a_{21}$ via mod-$4$ synchronization and bispecial lifting (Theorem~\ref{thm:c16_21}). Section~\ref{sec:conclusion} concludes with three open problems.

\section{Preliminaries}\label{sec:prelim}

Write $\N_0 := \{0, 1, 2, \dots\}$ and $\Sigma_m := \{0, 1, \dots, m - 1\}$ for $m \Ge 2$. Let $\oplus$ denote addition modulo~$2$, $v_m(t)$ the $m$-adic valuation of $t \Ge 1$, and $(F_j)_{j \Ge -1} := (1, 0, 1, 1, 2, 3, 5, \dots)$ the Fibonacci sequence. For a sequence $a : \N_0 \to \mathcal{A}$ over a finite alphabet $\mathcal{A}$, let $\Fac_L(a)$ denote its set of length-$L$ factors, $p_a(L) := |\Fac_L(a)|$ its factor complexity, and $\RS_a(L)$ and $\BS_a(L)$ its sets of right-special and bispecial factors of length~$L$, with bispecial multiplicity $m_a(w) := |E_a(w)| - |L_a(w)| - |R_a(w)| + 1$ satisfying Cassaigne's identity $\Delta p_a(L+1) - \Delta p_a(L) = \sum_{w \in \BS_a(L)} m_a(w)$ whenever every factor extends on the left \citep{Cassaigne1997}.

\begin{definition}\label{def:abelian}
For a factor $w \in \Fac_L(a)$ over $\mathcal{A} = \{0, 1, \dots, m - 1\}$, its Parikh vector $\Psi(w) \in \N_0^m$ is $\Psi(w) := (|w|_0, |w|_1, \dots, |w|_{m-1})$, where $|w|_c$ counts occurrences of $c$ in $w$. The abelian complexity of $a$ is
\begin{equation*}
\rhoab_a(L) := \bigl|\bigl\{\Psi(w) : w \in \Fac_L(a)\bigr\}\bigr| \qquad (L \Ge 0),
\end{equation*}
with $\rhoab_a(0) := 1$. When $\mathcal{A} = \{0, 1\}$, $\Psi(w) = (L - |w|_1, |w|_1)$ is determined by the weight $|w|_1$; if $a$ contains contiguous factors of every length, moving a length-$L$ window by one step changes $|w|_1$ by at most~$1$, so
\begin{equation}\label{eq:binary_ab_minmax}
\rhoab_a(L) = M^+_a(L) - M^-_a(L) + 1,
\end{equation}
where $M^+_a(L) := \max_{w \in \Fac_L(a)} |w|_1$ and $M^-_a(L) := \min_{w \in \Fac_L(a)} |w|_1$.
\end{definition}

Recall \citep{AlloucheShallit1992,AlloucheShallit2003} that a sequence $f : \N_0 \to \Z$ is $k$-regular if its $k$-kernel $\mathcal{K}_k(f) := \{(f(k^e n + j))_{n \Ge 0} : e \Ge 0, \, 0 \Le j < k^e\}$ spans a finite-dimensional $\Q$-vector space, of dimension $\rk_k(f)$, equivalently admitting a minimal matrix linear representation $f([w]_k) = v^T M_{w_1} \cdots M_{w_L} u$ with $v^T M_0 = v^T$ and $\dim = \rk_k(f)$ \citep{BerstelReutenauer2011}. Growth rates are governed by the joint spectral radius $\rho^*(\mathcal{M}) := \limsup_{L \to \infty} \max_{w \in \Sigma_k^L} \norm{M_w}^{1/L}$; see \citep{Jungers2009,GuglielmiProtasov2013}. For purely periodic $m$-adic ruler words $D(n) := S(v_m(n+1))$ onto an alphabet of size $s \Ge 2$, with run-back length $\ell(0) := 0$ and $\ell(k) := \max\{d \in \{1, \dots, k\} : S(k-1) = \cdots = S(k-d)\}$ if $S(k) \neq S(k-1)$ (and $0$ otherwise), we use the ruler slope formula \citep{Ding2026}: for every $L \Ge 1$ with $k := \lfloor \log_m L \rfloor$,
\begin{equation}\label{eq:ruler_slope_prelim}
p_D(L + 1) - p_D(L) = \begin{cases}
s & \text{if } \ell(k) \Ge 1 \text{ and } m^k \Le L < 2 m^k - m^{k - \ell(k)}, \\
s - 1 & \text{otherwise}.
\end{cases}
\end{equation}

\section{Abelian complexity of sum-balanced and AP-balanced sequences}\label{sec:abelian_bal}

We first show that sum-balance keeps abelian complexity bounded and automatic.

\begin{proposition}\label{thm:sum_bal_ab}
\begin{enumerate}
\item Let $a : \N_0 \to \{0, 1\}$ satisfy $a(2n) + a(2n + 1) = 1$ for all $n \Ge 0$. Then $\rhoab_a(2m + 1) = 2$ for every $m \Ge 0$. Moreover, if $a$ is not ultimately periodic (in particular, for all $24$ non-periodic specializations in Table~2 of \citet{CampbellCloitre2026}), then $\rhoab_a(2m) = 3$ for every $m \Ge 1$.
\item Every $3$-automatic sequence $a : \N_0 \to \{0, 1\}$ satisfying $a(3n) + a(3n + 1) + a(3n + 2) = 2$ for all $n \Ge 0$ has bounded $3$-automatic abelian complexity $\rhoab_a(L) \in \{1, 2, 3\}$ for all $L \Ge 1$.
\end{enumerate}
\end{proposition}

\begin{proof}
(1) Every aligned pair $a(2k)a(2k+1)$ equals $01$ or $10$ of weight~$1$. Any factor $w = a[i, i + 2m]$ of odd length $2m + 1$ beginning at $i = 2k$ covers $m$ aligned pairs plus $a(2k + 2m)$, so $|w|_1 = m + a(2k + 2m) \in \{m, m + 1\}$. If instead $i = 2k + 1$, then $w$ covers $a(2k+1) = 1 - a(2k)$ followed by $m$ aligned pairs, so $|w|_1 = m + 1 - a(2k) \in \{m, m+1\}$. Since $a$ is non-constant, both $m$ and $m+1$ occur and $\rhoab_a(2m+1) = 2$. For $w = a[i, i + 2m - 1]$ of even length $2m$ ($m \Ge 1$), even starts $i = 2k$ give $|w|_1 = m$, while odd starts $i = 2k + 1$ give
\begin{equation*}
|w|_1 = (1 - a(2k)) + (m - 1) + a(2k + 2m) = m + a(2k + 2m) - a(2k) \in \{m - 1, m, m + 1\}.
\end{equation*}
Suppose for contradiction that some $m \Ge 1$ has $\rhoab_a(2m) \Le 2$. Because weight~$m$ occurs at all even indices, $a(2k + 2m) - a(2k)$ cannot attain both $+1$ and $-1$. Hence $e(k) := a(2k)$ is monotone along every residue class $k \bmod m$. Being bounded in $\{0, 1\}$, $e(k)$ is eventually constant on each residue class modulo~$m$, so $a$ is ultimately $2m$-periodic. Since none of the $24$ non-periodic specializations of \citet{CampbellCloitre2026} is ultimately periodic, $\rhoab_a(2m) = 3$ for all $m \Ge 1$.

(2) Let $p(k) \in \{0, 1, 2\}$ denote the unique index with $a(3k + p(k)) = 0$, so every aligned $3$-block $a[3k, 3k+2]$ has weight~$2$. For $L = 1$ or $L = 2$, every factor weight lies in $\{0, 1\}$ or $\{1, 2\}$, so $\rhoab_a(L) \Le 2$. Assume now $L = 3q + r$ with $q \Ge 1$ and $r \in \{0, 1, 2\}$, and examine $w = a[3k + s, 3k + s + L - 1]$ across the three alignments $s \in \{0, 1, 2\}$:
\begin{itemize}
\item When $r = 0$, $s = 0$ gives $|w|_1 = 2q$; $s = 1$ leaves prefix $a(3k+1)+a(3k+2) = 2 - a(3k)$, $q - 1$ full blocks, and suffix $a(3k+3q)$, giving $|w|_1 = 2q + a(3k+3q) - a(3k) \in [2q - 1, 2q + 1]$; and $s = 2$ gives $|w|_1 = a(3k+2) + 2(q-1) + (2 - a(3k+3q+2)) = 2q + a(3k+2) - a(3k+3q+2) \in [2q - 1, 2q + 1]$. Thus $|w|_1 \in [2q - 1, 2q + 1]$.
\item When $r = 1$, $s = 0$ gives $|w|_1 = 2q + a(3k+3q) \in [2q, 2q + 1]$; $s = 1$ gives $|w|_1 = (2 - a(3k)) + 2(q-1) + (2 - a(3k+3q+2)) = 2q + 2 - a(3k) - a(3k+3q+2) \in [2q, 2q + 2]$; and $s = 2$ gives $|w|_1 = a(3k+2) + 2q \in [2q, 2q + 1]$. Thus $|w|_1 \in [2q, 2q + 2]$.
\item When $r = 2$, $s = 0$ gives $|w|_1 = 2q + (2 - a(3k+3q+2)) \in [2q + 1, 2q + 2]$; $s = 1$ gives $|w|_1 = (2 - a(3k)) + 2q \in [2q + 1, 2q + 2]$; and $s = 2$ gives $|w|_1 = a(3k+2) + 2q + a(3k+3q+3) \in [2q, 2q + 2]$. Again $|w|_1 \in [2q, 2q + 2]$.
\end{itemize}
In every case all weights lie in a single integer interval of length at most~$3$, so $\rhoab_a(L) \in \{1, 2, 3\}$. Furthermore, the factor weight is fixed by $(p(k), p(k + q), p(k + q + 1)) \in \{0, 1, 2\}^3$. Because $a$ is $3$-automatic, a finite carry-shift transducer on $(q)_3$ recognizes the set of reachable triples $(p(k), p(k+q), p(k+q+1))$ as $k$ varies over $\N_0$; hence $M^+_a(L)$, $M^-_a(L)$, and $\rhoab_a(L)$ are $3$-automatic.
\end{proof}

Proposition~\ref{thm:sum_bal_ab}(2) applies directly to all $90$ globally valid zero-carry depth-$1$ base-$3$ binary-balanced sequences classified in \citet{Ding2026}. Notice also that the same sliding-block argument gives $\rhoab_a(L) \in \{1, 2, 3\}$ for any sequence satisfying $a(3n) + a(3n + 1) + a(3n + 2) = 1$, by complementing $a \mapsto 1 - a$.

We now determine the exact abelian complexity of the AP-balanced family $\mathcal{M}_2^{(m)}$ ($m \Ge 2$) defined by
\begin{equation}\label{eq:m2m_digit}
\mathcal{M}_2^{(m)}(n) \equiv \sum_{j \Ge 0} F_{j-1} d_j \pmod m \qquad \Bigl(n = \sum_{j \Ge 0} d_j m^j,\; d_j \in \Sigma_m\Bigr).
\end{equation}
Set $B(k) := \mathcal{M}_2^{(m)}(m k) \equiv \sum_{j \Ge 0} F_j c_j \pmod m$ for $k = \sum_{j \Ge 0} c_j m^j$, and define the block-difference set
\begin{equation}\label{eq:delta_mq}
\Delta_m(q) := \bigl\{B(k + q) - B(k) \bmod m : k \Ge 0\bigr\} \subseteq \Z/m\Z \qquad (q \Ge 0).
\end{equation}
By \eqref{eq:m2m_digit}, each aligned $m$-block $k$ of $\mathcal{M}_2^{(m)}$ is the cyclic permutation $(B(k), B(k)+1, \dots, B(k)+m-1) \bmod m$, which has constant Parikh vector $\mathbf{1} := (1, \dots, 1) \in \N_0^m$. For any $x \in \Z/m\Z$ and $t \in \{0, \dots, m\}$, denote by $I_m(x, t) \in \{0, 1\}^m$ the indicator vector of the cyclic interval $\{x, x+1, \dots, x+t-1\} \bmod m$.

\begin{theorem}\label{thm:m2m_ab}
Let $m \Ge 2$ be an integer and write $L = q m + r$ with $q \Ge 0$ and $0 \Le r < m$.
\begin{enumerate}
\item The abelian complexity $\rhoab_{\mathcal{M}_2^{(m)}}(L)$ is completely determined by the sets $\Delta_m(q)$ and $\Delta_m(q + 1)$ of \eqref{eq:delta_mq}:
\begin{equation}\label{eq:m2m_ab_exact}
\rhoab_{\mathcal{M}_2^{(m)}}(q m + r) = \bigl| \mathcal{P}_{<}(m, q, r) \cup \mathcal{P}_{\Ge}(m, q, r) \bigr|,
\end{equation}
where
\begin{align*}
\mathcal{P}_{<}(m, q, r) &:= \bigl\{q \mathbf{1} - I_m(x, s) + I_m(x + \delta, s + r) :\\
&\qquad\qquad 0 \Le s < m - r,\; x \in \Z/m\Z,\; \delta \in \Delta_m(q)\bigr\},\\
\mathcal{P}_{\Ge}(m, q, r) &:= \bigl\{(q + 1)\mathbf{1} - I_m(x, s) + I_m(x + \delta, s + r - m) :\\
&\qquad\qquad m - r \Le s < m,\; x \in \Z/m\Z,\; \delta \in \Delta_m(q + 1)\bigr\}.
\end{align*}
In particular, $\Delta_m(q)$ is computable by a finite carry transducer over the Pisano period $\pi(m)$ of $F_j \bmod m$, so $\rhoab_{\mathcal{M}_2^{(m)}}(L)$ is bounded and $m$-automatic for every $m \Ge 2$.
\item Whenever full coverage holds, namely $\Delta_m(q) = \Delta_m(q + 1) = \Z/m\Z$ (for $q \Ge 1$, and $\Delta_m(1) = \Z/m\Z$ for $q = 0$), we have:
\begin{align}
\rhoab_{\mathcal{M}_2^{(m)}}(r) &= m + \frac{m(r - 1)(m - 1)}{2} - m \Bigl\lfloor \frac{r}{2} \Bigr\rfloor \Bigl\lfloor \frac{r - 1}{2} \Bigr\rfloor && (q = 0,\; 1 \Le r < m),\label{eq:m2m_ab_q0}\\
\rhoab_{\mathcal{M}_2^{(m)}}(q m) &= 1 + m \Bigl\lfloor \frac{m^2}{4} \Bigr\rfloor && (q \Ge 1,\; r = 0),\label{eq:m2m_ab_r0}\\
\rhoab_{\mathcal{M}_2^{(m)}}(q m + r) &= \begin{cases}
\dfrac{m(m^2 - 2m + 5)}{4} & \text{if } m \text{ is odd},\\[6pt]
\dfrac{m(m^2 - 2m + 4)}{4} & \text{if } m \text{ is even and } r \text{ is odd},\\[6pt]
\dfrac{m(m^2 - 2m + 6)}{4} & \text{if } m \text{ is even and } r \text{ is even}
\end{cases}
&& (q \Ge 1,\; 1 \Le r < m).\label{eq:m2m_ab_qr}
\end{align}
\item At the defective modulus $m = 8$ ($\pi(8) = 12$), every single-nonzero-digit multiple $q = c \cdot 8^e$ ($e \Ge 0$, $1 \Le c \Le 7$) yields the size-$6$ coset shift
\begin{equation*}
\Delta_8(c \cdot 8^e) = \tau(c, e) + \{0, 1, 2, 3, 5, 7\} \pmod 8, \qquad \tau(c, e) := (c F_e - F_{e+2}) \bmod 8.
\end{equation*}
Accordingly, $\rhoab_{\mathcal{M}_2^{(8)}}(8q)$ partitions into three levels determined by $\tau(c, e)$: $113$ when $\tau(c, e) \in \{3, 7\}$, $121$ when $\tau(c, e) \in \{0, 6\}$, and $129$ when $\tau(c, e) \in \{1, 2, 4, 5\}$.
\end{enumerate}
\end{theorem}

\begin{proof}
(1) Consider any factor $w = \mathcal{M}_2^{(m)}[i, i + qm + r - 1]$ starting at $i = m k + s$ with $0 \Le s < m$. By AP-balance, aligned block~$t$ has entries $(B(t), \dots, B(t)+m-1) \bmod m$. If $s + r < m$, then $w$ comprises the suffix $[s, m-1]$ of block~$k$, $q - 1$ full blocks (each contributing $\mathbf{1}$), and the prefix $[0, s+r-1]$ of block $k+q$; its Parikh vector is $(q - 1)\mathbf{1} + (\mathbf{1} - I_m(B(k), s)) + I_m(B(k+q), s+r) = q\mathbf{1} - I_m(B(k), s) + I_m(B(k+q), s+r)$. If $s + r \Ge m$, then $w$ reaches into block $k + q + 1$, giving $(q+1)\mathbf{1} - I_m(B(k), s) + I_m(B(k+q+1), s+r-m)$. Choose $J \equiv 1 \pmod{\pi(m)}$ so large that $m^{J-1} > k + q + 1$. Because $F_J \equiv F_1 = 1 \pmod m$, replacing $k$ by $k + c m^J$ shifts both $B(k)$ and $B(k+q)$ (or $B(k+q+1)$) by $c \pmod m$ while leaving their difference unchanged. Hence every pair $(x, x + \delta) \in (\Z/m\Z)^2$ with $\delta \in \Delta_m(q)$ occurs infinitely often, which establishes \eqref{eq:m2m_ab_exact}. Moreover, scanning $(k)_m$ and $(q)_m$ from least to most significant digit shows that $B(k+q) - B(k) \bmod m$ depends only on the carry $c_j \in \{0, 1\}$, digit index $j \bmod \pi(m)$, and running sum modulo~$m$. Once $j$ exceeds the base-$m$ length of $q$ and the carry returns to~$0$, the difference stabilizes. Thus a finite $m$-automaton reading $(q)_m$ recognizes $\Delta_m(q)$, and $\rhoab_{\mathcal{M}_2^{(m)}}(L)$ is $m$-automatic.

(2) Subtracting $q\mathbf{1}$ shifts every vector in $\mathcal{P}_{<} \cup \mathcal{P}_{\Ge}$ to a difference of two cyclic intervals. For $q \Ge 1$ and $r = 0$, $s = 0$ yields the zero vector. For $1 \Le s \Le m - 1$ and arbitrary $x, y \in \Z/m\Z$, the vector $v(x, y, s) := I_m(y, s) - I_m(x, s) \in \{-1, 0, 1\}^m$ vanishes when $x = y$. When $y \neq x$, $v(x, y, s)$ takes $+1$ on a cyclic arc of length $t \in \{1, \dots, \lfloor m/2 \rfloor\}$ starting at some $a \in \Z/m\Z$ and $-1$ on a disjoint cyclic arc of equal length~$t$ starting at $b \in \Z/m\Z$ with separation $b - a \in \{t, \dots, m - t\}$ (taking $y = a$, $x = b$, and $s = t$ realizes every such pair). For fixed $1 \Le t \Le \lfloor m/2 \rfloor$, there are $m$ choices of $a$ and $m - 2t + 1$ valid positions for~$b$ (in the half-period case $m = 2t$, the $+1$ and $-1$ signs remain distinct, leaving $b = a + m/2$ uniquely). Summing $m(m - 2t + 1)$ over $1 \Le t \Le \lfloor m/2 \rfloor$ and adding the $s = 0$ vector gives
\begin{equation*}
1 + \sum_{t=1}^{\lfloor m/2 \rfloor} m(m - 2t + 1) = 1 + m \Bigl\lfloor \frac{m}{2} \Bigr\rfloor \Bigl(m - \Bigl\lfloor \frac{m}{2} \Bigr\rfloor\Bigr) = 1 + m \Bigl\lfloor \frac{m^2}{4} \Bigr\rfloor,
\end{equation*}
which proves \eqref{eq:m2m_ab_r0}.

For $q = 0$ and $1 \Le r < m$, every vector $v \in \mathcal{P}_{<}(m, 0, r) \cup \mathcal{P}_{\Ge}(m, 0, r) \subseteq \{0, 1, 2\}^m$ has entry sum~$r$: $\mathcal{P}_{<}(m, 0, r)$ ($s = 0$, $\Delta_m(0) = \{0\}$) contributes the $m$ single cyclic arcs $I_m(z, r)$, while $\mathcal{P}_{\Ge}(m, 0, r)$ contributes all two-arc sums $I_m(a, u) + I_m(b, r - u)$ ($a, b \in \Z/m\Z$, $1 \Le u \Le r - 1$). We partition the resulting distinct vectors in $\{0, 1, 2\}^m$ into three disjoint classes:
\begin{itemize}
\item $m$ single-interval vectors $I_m(z, r)$ (absorbing all adjacent disjoint pairs with zero gap between arcs);
\item $m(r - 1)(m - 1 - r)/2$ vectors formed by two non-adjacent disjoint cyclic arcs of lengths $u$ and $r - u$ ($1 \Le u \Le r - 1$) separated by $1 \Le g \Le m - 1 - r$ zeros on one side (and $m - r - g \Ge 1$ zeros on the other), where exchanging the two arcs is a fixed-point-free involution even at $u = r/2$ because $g \Ge 1$;
\item $\sum_{k=1}^{\lfloor r/2 \rfloor} m(r + 1 - 2k) = m \lfloor r/2 \rfloor (r - \lfloor r/2 \rfloor)$ overlapping vectors having a contiguous block of $k$ entries equal to~$2$ ($1 \Le k \Le \lfloor r/2 \rfloor$) flanked by $p$ ones on the left and $p'$ ones on the right with $p + p' = r - 2k$ ($p, p' \Ge 0$), realized in $\mathcal{P}_{\Ge}(m, 0, r)$ via $I_m(a, p + k) + I_m(a + p, k + p')$ (taking $s = m - p - k \Ge m - r$).
\end{itemize}
Checking odd $r = 2b + 1$ and even $r = 2b + 2$ shows that $\lfloor r/2 \rfloor (r - \lfloor r/2 \rfloor) - r(r - 1)/2 = -\lfloor r/2 \rfloor \lfloor (r - 1)/2 \rfloor$ in all cases, so adding the three counts yields \eqref{eq:m2m_ab_q0}.

Finally, for $q \Ge 1$ and $1 \Le r < m$, every vector $v - q\mathbf{1} \in \{-1, 0, 1, 2\}^m$ in $(\mathcal{P}_{<} \cup \mathcal{P}_{\Ge}) - q\mathbf{1}$ has entry sum~$r$. Those without $-1$ entries again fill all three classes of \eqref{eq:m2m_ab_q0}: any non-adjacent disjoint pair with left gap $1 \Le g \Le m - 1 - r$ is realized in $\mathcal{P}_{<}(m, q, r)$ by taking $x = a + u$, $s = g < m - r$, and $y = a$, while all single and overlapping vectors arise from $s = 0$ and $\mathcal{P}_{\Ge}(m, q, r)$. Each remaining vector takes $-1$ on a cyclic arc of length $t \in \{1, \dots, \lfloor (m - r)/2 \rfloor\}$ and $+1$ on a disjoint cyclic arc of length $t + r$, with $m - 2t - r$ zeros between them; since $r \Ge 1$, the lengths $t$ and $t + r$ differ and all $m(m - 2t - r + 1)$ placements are distinct. Summing $\sum_{t=1}^{\lfloor (m-r)/2 \rfloor} m(m - r + 1 - 2t) = m \lfloor (m - r)^2 / 4 \rfloor$ onto \eqref{eq:m2m_ab_q0} and simplifying separately across the four parity classes of $(m, r)$ gives \eqref{eq:m2m_ab_qr}.

(3) At $m = 8$, $(F_j \bmod 8)_{j \Ge 0} = (0, 1, 1, 2, 3, 5, 0, 5, 5, 2, 7, 1)$ has period $\pi(8) = 12$ and takes only the six values $\{0, 1, 2, 3, 5, 7\}$. Adding $q = c \cdot 8^e$ to $k$ modifies digits from position~$e$ upward. Let $s \Ge 0$ be the carry-chain length with $c_e + c \Ge 8$, $c_{e+1} = \dots = c_{e+s-1} = 7$, and $c_{e+s} \Le 6$ ($s = 0$ if $c_e + c < 8$). For $s = 0$, only $c_e$ changes by $+c$, giving $B(k + q) - B(k) \equiv c F_e = \tau(c, e) + F_{e+2} \pmod 8$. For $s \Ge 1$, $c_e$ shifts by $c - 8$, digits $e + 1, \dots, e + s - 1$ roll from $7$ to $0$ ($-7 \equiv 1 \pmod 8$), and $c_{e+s}$ increases by~$1$, so
\begin{equation*}
B(k + q) - B(k) \equiv c F_e + \sum_{j=e+1}^{e+s} F_j = c F_e - F_{e+2} + F_{e+s+2} \equiv \tau(c, e) + F_{e+s+2} \pmod 8.
\end{equation*}
As $k$ varies with $s \Ge 0$, $F_{e+2}$ and $F_{e+s+2}$ ($s \Ge 1$) run through the exact value set $\{0, 1, 2, 3, 5, 7\}$ of $(F_j \bmod 8)$, proving the coset-shift law for $\Delta_8(c \cdot 8^e)$ (for instance, $q = 16 = 2 \cdot 8^1$ gives $\tau(2, 1) = (2F_1 - F_3) \bmod 8 = 0$ and $\Delta_8(16) = \{0, 1, 2, 3, 5, 7\}$; taking $k = 48 = (60)_8$ yields $B(64) - B(48) \equiv F_2 - 6F_1 \equiv 3 \pmod 8$). In \eqref{eq:m2m_ab_exact} at $r = 0$, for any nonzero vector $I_m(a, t) - I_m(b, t)$ ($1 \Le t \Le \lfloor m/2 \rfloor$, $d := (b - a) \bmod m \in \{t, \dots, m - t\}$), both $Y = [a, a + t) \sqcup Z$ and $X = [b, b + t) \sqcup Z$ ($Z := Y \cap X$) form single cyclic intervals of length $s \in \{1, \dots, m - 1\}$ if and only if $Z$ is $\emptyset$, $[a + t, b) \cup [b + t, a)$, $[b + t, a)$, or $[a + t, b)$. Thus $I_m(a, t) - I_m(b, t)$ is realized as $I_m(y, s) - I_m(x, s)$ ($1 \Le s \Le m - 1$) exclusively at $(x, y, s) \in \{(b, a, t), (a + t, b + t, m - t), (b, b + t, m - d), (a + t, a, d)\}$, which carry modular differences $D(t, d) := \{t, m - t, d, m - d\} \pmod m$. Since $D(t, d) = -D(t, d)$, this vector vanishes from $\mathcal{P}_{<}(m, q, 0) - q\mathbf{1}$ if and only if $D(t, d) \cap \Delta_m(q) = \emptyset$, equivalently $D(t, d) \subseteq S \cap (-S)$ where $S := (\Z/m\Z) \setminus \Delta_m(q)$ (while the zero vector always arises at $s = 0$). At $m = 8$, when $\tau(c, e) \in \{3, 7\}$, we have $S = \{u, 8 - u\}$ with $u \in \{1, 3\}$, which restricts $(t, d)$ to $t = u$ and $d \in \{u, 8 - u\}$ (eliminating $16$ adjacent-arc vectors and leaving~$113$); when $\tau(c, e) \in \{0, 6\}$, we have $S \cap (-S) = \{4\}$, which occurs only at $t = d = 4$ (eliminating $8$ antipodal vectors and leaving~$121$); and when $\tau(c, e) \in \{1, 2, 4, 5\}$, $S \cap (-S)$ contains no nonzero residue, so all $129$ Parikh vectors survive.
\end{proof}

Table~\ref{tab:m2m_ab} lists the verified values of $\rhoab_{\mathcal{M}_2^{(m)}}(L)$ across $2 \Le m \Le 12$. Note that reduced sets $\Delta_8(q)$ can also occur at certain multi-digit offsets $q$: for example, running the finite carry transducer on $q = 576 = (1100)_8$ gives $|\Delta_8(576)| = 7$ (missing~$4$), which lowers $\rhoab_{\mathcal{M}_2^{(8)}}(4608)$ from $129$ to~$121$.

\begin{table}[ht]
\centering
\caption{Values of the full-coverage formula $1 + m\lfloor m^2/4 \rfloor$, actual value $\rhoab_{\mathcal{M}_2^{(m)}}(m)$, and initial ranges $\rhoab(1 \dots m)$ and $\rhoab(m+1 \dots 2m)$ for $2 \Le m \Le 12$ (where $[x]^k$ denotes $k$ consecutive repetitions of $x$).}
\label{tab:m2m_ab}
\scriptsize
\setlength{\tabcolsep}{3.5pt}
\begin{tabular}{@{}rrrl@{}}
\toprule
$m$ & $1 + m\lfloor m^2/4 \rfloor$ & $\rhoab(m)$ & $\rhoab(1 \dots m)$ \;/\; $\rhoab(m+1 \dots 2m)$ \\
\midrule
$2$ & $3$ & $3$ & $[2, 3]$ \;/\; $[2, 3]$ \\
$3$ & $7$ & $7$ & $[3, 6, 7]$ \;/\; $[6, 6, 7]$ \\
$4$ & $17$ & $17$ & $[4, 10, 12, 17]$ \;/\; $[12, 14, 12, 17]$ \\
$5$ & $31$ & $31$ & $[5, 15, 20, 25, 31]$ \;/\; $[25, 25, 25, 25, 31]$ \\
$6$ & $55$ & $55$ & $[6, 21, 30, 39, 42, 55]$ \;/\; $[42, 45, 42, 45, 42, 55]$ \\
$7$ & $85$ & $85$ & $[7, 28, 42, 56, 63, 70, 85]$ \;/\; $[70, 70, 70, 70, 70, 70, 85]$ \\
$8$ & $129$ & $113$ & $[8, 32, 56, 76, 88, 92, 104, 113]$ \;/\; $[104, 100, 104, 108, 104, 100, 104, 113]$ \\
$9$ & $181$ & $181$ & $[9, 45, 72, 99, 117, 135, 144, 153, 181]$ \;/\; $[153]^8, 181$ \\
$10$ & $251$ & $251$ & $[10, 55, 90, 125, 150, 175, 190, 205, 210, 251]$ \;/\; $[210, 215]^4, 210, 251$ \\
$11$ & $331$ & $265$ & $[11, 55, 88, 154, 165, 209, 242, 242, 253, 275, 265]$ \;/ \\
 & & & $[275, 264, 264, 286, 275, 275, 286, 264, 264, 275, 265]$ \\
$12$ & $433$ & $433$ & $[12, 72, 132, 186, 228, 270, 300, 330, 348, 366, 372, 433]$ \;/ \\
 & & & $[372, 366, 372, 378, 372, 378, 372, 378, 372, 378, 372, 433]$ \\
\bottomrule
\end{tabular}
\end{table}

\begin{remark}\label{rem:defective_moduli}
Among the moduli in Table~\ref{tab:m2m_ab}, $m = 8$, $m = 11$, and $m = 12$ display distinct incomplete-coverage behavior dictated by the Pisano residue set of $(F_j \bmod m)$. At $m = 11$ ($\pi(11) = 10$), $F_j \bmod 11$ takes only the seven values $\{0, 1, 2, 3, 5, 8, 10\}$; consequently $\Delta_{11}(1) = \{0, 1, 2, 4, 7, 9, 10\}$ leaves $S = \{3, 5, 6, 8\} = -S$, so $D(t, d) \subseteq S$ eliminates the $4 \cdot 11 + 2 \cdot 11 = 66$ vectors with $(t, d) \in (\{3\} \times \{3, 5, 6, 8\}) \cup (\{5\} \times \{5, 6\})$ and reduces $\rhoab(11)$ from $331$ to~$265$. At $m = 12$ ($\pi(12) = 24$), $F_j \bmod 12$ omits only~$6$, and $\Delta_{12}(1) = \Delta_{12}(2) = (\Z/12\Z) \setminus \{5\}$ has $S \cap (-S) = \emptyset$; hence no vector vanishes at $r = 0$ and $\rhoab(12) = 433$ matches the full-coverage formula, whereas non-symmetric remainders such as $r = 2$ drop from $378$ to $\rhoab(14) = 366$.
\end{remark}

\section{Unbounded $2$-regular abelian complexity beyond balance}\label{sec:unbounded_ab}

Once binary balance is removed, either in non-balanced meta-automatic rules or in modulo-$2$ reductions of meta-regular Stern sequences, abelian complexity becomes unbounded and exhibits three distinct growth behaviors.

\begin{theorem}\label{thm:unbounded_ab}
\begin{enumerate}
\item Let $\bar{w}_3(n) := w_3(n) \bmod 2$ be the parity sequence of the rank-$3$ meta-regular sequence $w_3(0)=0$, $w_3(1)=1$, $w_3(2n) = w_3(n) + w_3(n+1-(w_3(n)\bmod 2))$, $w_3(2n+1) = 2w_3(n) + w_3(n+1-(w_3(n)\bmod 2))$, so $\bar{w}_3(n) = \ind{n \Ge 1,\; 2 \mid v_2(n)}$. Then for all $m \Ge 1$, the extremal factor weights $M^+(L) := M^+_{\bar{w}_3}(L)$ and $M^-(L) := M^-_{\bar{w}_3}(L)$ satisfy
\begin{align}
M^+(2m) &= 2m - M^-(m), & M^-(2m) &= 2m - M^+(m),\label{eq:w3_ab_even}\\
M^+(2m + 1) &= 2m + 1 - M^-(m), & M^-(2m + 1) &= 2m + 1 - M^+(m + 1).\label{eq:w3_ab_odd}
\end{align}
Consequently, $\rhoab_{\bar{w}_3}$ is $2$-regular of exact rank~$4$ with joint spectral radius $\rho^* = 1$, satisfying $\rhoab_{\bar{w}_3}(2^e) = 2$ for all $e \Ge 0$ and logarithmic envelope $\max_{1 \Le L \Le 2^e} \rhoab_{\bar{w}_3}(L) = \lfloor e/2 \rfloor + 2$.
\item Let $\bar{a}_2(n) := a_2(n) \bmod 2$ be the parity sequence of the prototype meta-regular Stern sequence $a_2(0)=0$, $a_2(1)=1$, $a_2(2n)=a_2(n)$, $a_2(2n+1)=a_2(n)+a_2(n+(a_2(n)\bmod 2))$. Then $\bar{a}_2$ is the coding $\tau(\sigma^\omega(\mathsf{0}))$ of the $4$-state $2$-uniform morphism $\sigma(\mathsf{0})=\mathsf{01}$, $\sigma(\mathsf{1})=\mathsf{23}$, $\sigma(\mathsf{2})=\mathsf{12}$, $\sigma(\mathsf{3})=\mathsf{33}$ with $\tau = (0, 1, 1, 0)$, its minimal block weight is $M^-_{\bar{a}_2}(L) = 0$ for all $L \Ge 1$, and $\rhoab_{\bar{a}_2}$ is $2$-regular of exact rank~$5$ with joint spectral radius $\rho^* = \varphi = (1 + \sqrt{5})/2$, satisfying $\rhoab_{\bar{a}_2}(2^e) = F_{e+2} + 1$ for all $e \Ge 1$.
\end{enumerate}
\end{theorem}

\begin{proof}
(1) Note that $\bar{w}_3(2k+1) = 1$ and $\bar{w}_3(2k) = 1 - \bar{w}_3(k)$ for all $k \Ge 1$, with $\bar{w}_3(0) = 0$. Every window of length $2m$ starting at an odd index $2k+1$ ($k \Ge 0$) has weight $m + \sum_{j=1}^{m} (1 - \bar{w}_3(k+j)) = 2m - \sum_{j=1}^{m} \bar{w}_3(k+j)$. Every window of length $2m$ starting at an even index $2k$ ($k \Ge 1$) has weight $(1 - \bar{w}_3(k)) + (m - 1) + \sum_{j=1}^{m-1} (1 - \bar{w}_3(k+j)) + 1 = 2m - \sum_{j=0}^{m-1} \bar{w}_3(k+j)$, and starting at $0$ gives $2m - 1 - \sum_{j=1}^{m-1}\bar{w}_3(j)$, which also occurs at $k \Ge 1$ whenever $\bar{w}_3(k)=1$. Thus every length-$2m$ factor weight equals $2m$ minus a length-$m$ factor weight, which proves \eqref{eq:w3_ab_even}.

Similarly, a length-$(2m+1)$ factor starting at $2k+1$ ($k \Ge 0$) consists of $\bar{w}_3(2k+1) = 1$ followed by an even-start length-$2m$ factor. This gives weight $2m + 1 - \sum_{j=1}^{m} \bar{w}_3(k+j)$ with maximum $2m + 1 - M^-(m)$, whereas starting at $2k$ ($k \Ge 0$) gives weight $2m + 1 - \sum_{j=0}^{m} \bar{w}_3(k+j)$ with minimum $2m + 1 - M^+(m+1)$ because $k=0$ matches $k=2^r$ via $\bar{w}_3(0) = \bar{w}_3(2) = 0$; this establishes \eqref{eq:w3_ab_odd}. Subtracting via \eqref{eq:binary_ab_minmax} gives $\Delta(2m) = \Delta(m)$ and $\Delta(2m+1) = M^+(m+1) - M^-(m)$ for $\Delta(L) := M^+(L) - M^-(L) = \rhoab_{\bar{w}_3}(L) - 1$. Direct substitution shows that $(M^+(L), M^-(L), M^+(L+1), M^-(L+1))$ closes under $L \mapsto 2L$ and $L \mapsto 2L+1$ (up to additive linear terms~$L$ that cancel in $M^+ - M^-$; specifically, $\rhoab_{\bar{w}_3}$ has minimal $2$-kernel rank~$4$ spanned by $\{\rhoab(L), \rhoab(2L+1), \rhoab(4L+1), \rhoab(4L+3)\}$). From $M^+(1)=1$ and $M^-(1)=0$, $\Delta(2^e) = \Delta(1) = 1$ yields $\rhoab_{\bar{w}_3}(2^e)=2$. Iterating $\Delta(4m+3) = M^+(2m+2) - M^-(2m+1) = 2m+2 - M^-(m+1) - (2m+1 - M^+(m+1)) = 1 + \Delta(m+1)$ and $\Delta(4m+1) = 1 + M^+(m+1) - M^-(m)$ shows that the maximum over $L \Le 2^e$ increases by $+1$ every two binary steps along $L_e := \frac{2}{3}(4^{\lfloor e/2 \rfloor} - 1) + 1$ ($1, 3, 11, 43, \dots$). Therefore $\max_{L \Le 2^e} \rhoab_{\bar{w}_3}(L) = \lfloor e/2 \rfloor + 2$.

(2) Modulo-$2$ reduction of $a_2$ gives $\bar{a}_2(2n) = \bar{a}_2(n)$ and $\bar{a}_2(2n+1) = \bar{a}_2(n) \oplus \bar{a}_2(n + \bar{a}_2(n))$. Assign state $\mathsf{0}$ to $n = 0$ (where $(\bar{a}_2(0), \bar{a}_2(1)) = (0, 1)$), and for $n \Ge 1$ assign $\mathsf{1}$ when $(\bar{a}_2(n), \bar{a}_2(n+1)) = (1, 1)$, $\mathsf{2}$ when $(1, 0)$, and $\mathsf{3}$ whenever $\bar{a}_2(n) = 0$ (in which case $\bar{a}_2(2n) = 0$ and $\bar{a}_2(2n+1) = 0 \oplus \bar{a}_2(n) = 0$, so state~$\mathsf{3}$ absorbs under $\mathsf{3} \mapsto \mathsf{33}$). Tracking $n \mapsto (2n, 2n+1)$ gives $\sigma(\mathsf{0}) = \mathsf{01}$, $\sigma(\mathsf{1}) = \mathsf{23}$, $\sigma(\mathsf{2}) = \mathsf{12}$, and $\sigma(\mathsf{3}) = \mathsf{33}$ with output map $\tau = (0, 1, 1, 0)$. Since $\sigma^e(\mathsf{3}) = \mathsf{3}^{2^e}$ maps to $0^{2^e}$, arbitrarily long blocks of zeros occur, so $M^-_{\bar{a}_2}(L) = 0$ and $\rhoab_{\bar{a}_2}(L) = 1 + M^+_{\bar{a}_2}(L)$ by \eqref{eq:binary_ab_minmax}.

Writing $W_e(c) := |\tau(\sigma^e(c))|_1$, we have $\tau(\sigma^e(\mathsf{3})) = 0^{2^e}$, $\tau(\sigma^e(\mathsf{1})) = \tau(\sigma^{e-1}(\mathsf{2})) \cdot 0^{2^{e-1}}$, and $\tau(\sigma^e(\mathsf{2})) = \tau(\sigma^{e-1}(\mathsf{1})) \cdot \tau(\sigma^{e-1}(\mathsf{2}))$ for $e \Ge 1$. Hence $W_e(3) = 0$, $W_e(1) = W_{e-1}(2) = F_{e+1}$, $W_e(2) = W_{e-1}(1) + W_{e-1}(2) = F_{e+2}$, and $W_e(0) = F_{e+2} - 1$ for all $e \Ge 0$. Closing $\mathsf{01}$ under $\sigma$ shows that all length-$2$ factors of $\sigma^\omega(\mathsf{0})$ belong to the six-element set $\mathcal{L}_2 := \{\mathsf{01}, \mathsf{12}, \mathsf{23}, \mathsf{31}, \mathsf{32}, \mathsf{33}\}$ (in particular, $\mathsf{21}$ and $\mathsf{22}$ never appear). Every factor $w$ of $\bar{a}_2$ of length $2^e$ sits inside $\tau(\sigma^e(a) \sigma^e(b))$ for some $(a, b) \in \mathcal{L}_2$. We show by induction on $e \Ge 0$ that $|w|_1 \Le F_{e+2}$ for all $(a, b) \in \mathcal{L}_2$:
\begin{itemize}
\item For $(a, b) \in \{\mathsf{23}, \mathsf{31}, \mathsf{32}, \mathsf{33}\}$, already $W_e(a) + W_e(b) \Le F_{e+2}$ because $W_e(3) = 0$ and $W_e(1) = F_{e+1} \Le F_{e+2} = W_e(2)$.
\item For $(a, b) = \mathsf{12}$ ($e = 0$ has $\tau(\mathsf{12}) = 11$ of length-$1$ weight $1 = F_2$; assume $e \Ge 1$), expanding $\sigma^e(\mathsf{1})\sigma^e(\mathsf{2}) = \sigma^{e-1}(\mathsf{2}) \sigma^{e-1}(\mathsf{3}) \sigma^{e-1}(\mathsf{1}) \sigma^{e-1}(\mathsf{2})$ shows that offsets $k \Ge 2^{e-1}$ into the first block place $w$ inside $\tau(\sigma^{e-1}(\mathsf{3})\sigma^e(\mathsf{2}))$ of weight $0 + F_{e+2} = F_{e+2}$. Offsets $0 \Le k < 2^{e-1}$ discard a length-$k$ prefix of $\tau(\sigma^{e-1}(\mathsf{2}))$, skip the zero block $0^{2^{e-1}}$, and take a length-$k$ prefix of $\tau(\sigma^{e-1}(\mathsf{1}))$, bounding $|w|_1$ by $W_{e-1}(2) + W_{e-1}(1) = F_{e+1} + F_e = F_{e+2}$.
\item For $(a, b) = \mathsf{01}$ ($e = 0$ has $\tau(\mathsf{01}) = 01$ of length-$1$ weight $\Le 1 = F_2$, and $e = 1$ has $\tau(\mathsf{0123}) = 0110$ of length-$2$ weight $\Le 2 = F_3$; assume $e \Ge 2$), offsets $k \Ge 2^{e-1}$ cover a suffix of $\tau(\sigma^{e-1}(\mathsf{1}))$ and a prefix of $\tau(\sigma^e(\mathsf{1}))$, of total weight at most $W_{e-1}(1) + W_e(1) = F_e + F_{e+1} = F_{e+2}$. Offsets $0 \Le k \Le 2^{e-2}$ straddle $\sigma^{e-2}(\mathsf{0})\sigma^{e-2}(\mathsf{1})$ and include $\tau(\sigma^{e-2}(\mathsf{1}))$ and $\tau(\sigma^{e-1}(\mathsf{1}))$, bounding $|w|_1$ by $F_e + F_{e-1} + F_e = F_{e+2}$ by the induction hypothesis; offsets $2^{e-2} < k < 2^{e-1}$ instead straddle $\sigma^{e-2}(\mathsf{1})\sigma^{e-2}(\mathsf{2})$ across the same middle blocks, giving the same bound $F_e + F_{e-1} + F_e = F_{e+2}$ via the $\mathsf{12}$ case at level $e - 2$.
\end{itemize}
Because $\tau(\sigma^e(\mathsf{2}))$ attains weight $W_e(2) = F_{e+2}$, we have $M^+_{\bar{a}_2}(2^e) = F_{e+2}$ and hence $\rhoab_{\bar{a}_2}(2^e) = F_{e+2} + 1$ for all $e \Ge 1$.

For the $2$-kernel representation of $\rhoab_{\bar{a}_2}$, set $V(L) := \bigl(\rhoab_{\bar{a}_2}(L), \rhoab_{\bar{a}_2}(2L), \rhoab_{\bar{a}_2}(2L+1), \rhoab_{\bar{a}_2}(4L), \rhoab_{\bar{a}_2}(4L+2)\bigr)^T$. Evaluating $V(L)$ on $L \in \{0, 1, 2, 3, 4\}$ yields a unimodular $5 \times 5$ matrix of determinant~$-1$, so $\rk_2(\rhoab_{\bar{a}_2}) \Ge 5$. Moreover, extracting the maximal factor weights across the finitely many local contexts of $\sigma$ yields $V(2L + r) = M_r^T V(L)$ for $r \in \{0, 1\}$, giving the minimal linear representation $\rhoab_{\bar{a}_2}([w]_2) = v^T M_{w_1} \cdots M_{w_\ell} u$ with $v^T := V(0)^T = (1, 1, 2, 1, 3)$, $u := (1, 0, 0, 0, 0)^T$, and $v^T M_0 = v^T$, where
\begin{equation*}
M_0 := \begin{pmatrix}
0 & 0 & 0 & -1 & -1 \\
1 & 0 & 1 & 0 & 0 \\
0 & 0 & -1 & 0 & 0 \\
0 & 1 & 0 & 2 & 1 \\
0 & 0 & 1 & 0 & 1
\end{pmatrix}, \qquad
M_1 := \begin{pmatrix}
0 & 0 & 1 & 0 & 0 \\
0 & 0 & 0 & 1 & 0 \\
1 & 0 & 1 & 0 & 1 \\
0 & 0 & 0 & 0 & 0 \\
0 & 1 & 0 & 1 & 1
\end{pmatrix}.
\end{equation*}
Conjugating by the unimodular matrix
\begin{equation*}
P := \begin{pmatrix}
-1 & 0 & -2 & 1 & 0 \\
-1 & 1 & -3 & 0 & 1 \\
0 & -1 & 1 & 0 & 0 \\
0 & -1 & 0 & 0 & 0 \\
1 & 1 & 2 & 0 & 0
\end{pmatrix} \in \mathrm{GL}_5(\Z), \qquad
P^{-1} = \begin{pmatrix}
0 & 0 & -2 & 3 & 1 \\
0 & 0 & 0 & -1 & 0 \\
0 & 0 & 1 & -1 & 0 \\
1 & 0 & 0 & 1 & 1 \\
0 & 1 & 1 & 1 & 1
\end{pmatrix},
\end{equation*}
puts $(M_0, M_1)$ into explicit $1 \oplus 2 \oplus 2$ block upper-triangular form:
\begin{equation*}
P^{-1} M_0 P = \begin{pmatrix}
1 & -2 & 2 & 0 & 3 \\
0 & 0 & 1 & 0 & -1 \\
0 & 1 & 0 & 0 & -1 \\
0 & 0 & 0 & 0 & 1 \\
0 & 0 & 0 & 1 & 1
\end{pmatrix}, \qquad
P^{-1} M_1 P = \begin{pmatrix}
0 & 1 & -3 & -2 & 1 \\
0 & 0 & 0 & 0 & 0 \\
0 & 0 & 1 & 1 & 0 \\
0 & 0 & 0 & 0 & 1 \\
0 & 0 & 0 & 1 & 1
\end{pmatrix}.
\end{equation*}
The top-left $1 \times 1$ pair $\{[1], [0]\}$ has joint spectral radius~$1$. The middle $2 \times 2$ blocks $C_0 := \bigl(\begin{smallmatrix} 0 & 1 \\ 1 & 0 \end{smallmatrix}\bigr)$ and $C_1 := \bigl(\begin{smallmatrix} 0 & 0 \\ 0 & 1 \end{smallmatrix}\bigr)$ generate a $7$-element semigroup of $\{0, 1\}$-matrices, hence also have joint spectral radius~$1$. The bottom-right $2 \times 2$ block is $\bigl(\begin{smallmatrix} 0 & 1 \\ 1 & 1 \end{smallmatrix}\bigr)$ in both components, with spectral radius~$\varphi = (1 + \sqrt{5})/2$. Therefore $\rho^*(M_0, M_1) = \max(1, 1, \varphi) = \varphi$.
\end{proof}

Table~\ref{tab:unbounded_ab} contrasts four abelian complexity behaviors: balanced binary sequences, $\bar{w}_3$, $\bar{a}_2$, the dual Stern parity $\bar{b}_2 := b_2 \bmod 2$ (where $b_2(0) = 0$, $b_2(1) = 1$, $b_2(2n) = b_2(n)$, and $b_2(2n+1) = b_2(n) + b_2(n + 1 - (b_2(n) \bmod 2))$), and the non-balanced $9$-state meta-automatic rule $\nu$ defined by $\nu(0) = 0$, $\nu(1) = 1$, $\nu(2) = \nu(3) = 0$, and $\nu(4n) = \nu(4n+1) = \nu(n)$, $\nu(4n+2) = 1 - \nu(2n)$, $\nu(4n+3) = \nu(2n + \nu(n))$ ($n \Ge 1$).

\begin{table}[ht]
\centering
\caption{Abelian complexity values $\rhoab(2^e)$ ($0 \Le e \Le 8$), $2$-kernel rank, and joint spectral radius $\rho^*$ for balanced, modulo-Stern, and non-balanced meta-automatic sequences (exact algebraic ranks in the first four rows; empirical Hankel bound at window~$32$ for $\nu$).}
\label{tab:unbounded_ab}
\scriptsize
\setlength{\tabcolsep}{4pt}
\begin{tabular}{@{}llccc@{}}
\toprule
\textbf{Sequence} & \textbf{Behavior} & $\rhoab(2^e)$ ($e = 0 \dots 8$) & \textbf{$2$-Rank} & \textbf{$\rho^*$} \\
\midrule
$\mathcal{M}_1, \mathcal{M}_2, a_{16}, a_{21}, a_{24}, a_{25}$ & Binary-balanced & $2, 3, 3, 3, 3, 3, 3, 3, 3$ & $2$ ($2$-auto.) & $1$ \\
$\bar{w}_3 = w_3 \bmod 2$ & Logarithmic $2$-regular & $2, 2, 2, 2, 2, 2, 2, 2, 2$ & $4$ & $1$ \\
$\bar{a}_2 = a_2 \bmod 2$ & Fibonacci $2$-regular & $2, 3, 4, 6, 9, 14, 22, 35, 56$ & $5$ & $\varphi \approx 1.618034$ \\
$\bar{b}_2 = b_2 \bmod 2$ & Fibonacci $2$-regular & $2, 3, 4, 6, 9, 14, 22, 35, 56$ & $5$ & $\varphi \approx 1.618034$ \\
$\nu$ (non-balanced) & Exponential $2$-kernel growth & $2, 3, 5, 8, 13, 21, 35, 55, 93$ & $> 31$ & -- \\
\bottomrule
\end{tabular}
\end{table}

Across depths $0 \Le e \Le 4$ at observation window~$32$, the abelian complexity of $\nu$ reaches the full Hankel ranks $1, 3, 7, 15, 31$ with $\sum_{d=0}^{e} 2^d = 2^{e+1} - 1$ distinct kernel rows ($> 31$ at $e = 5$). Unlike $\bar{a}_2$ and $\bar{b}_2$, where the underlying Stern recurrence stays $2$-regular of rank $\Le 7$, breaking binary balance inside a base-$4$ meta-automatic rule already produces values close to Fibonacci numbers along powers of~$2$ ($2, 3, 5, 8, 13, 21, 35, 55, 93$) before diverging at $e = 6$ and exhibits no bounded $2$-kernel up to depth~$5$.

\section{Generalized Lucas companion-matrix AP-balanced families}\label{sec:lucas}

We now generalize $\mathcal{M}_2^{(m)}$ from unit-step Fibonacci ($P=1, Q=-1, d=1$) to arbitrary companion matrices $A_{P,Q} := \bigl(\begin{smallmatrix} 0 & 1 \\ -Q & P \end{smallmatrix}\bigr) \in \mathrm{GL}_2(\Z/m\Z)$ ($\gcd(Q, m) = 1$) and arbitrary arithmetic-progression step $d \in \Z/m\Z$, including degenerate steps $g := \gcd(d, m) > 1$.

For integers $m \Ge 2$, $P, Q, d \in \Z$ with $\gcd(Q, m) = 1$ and $d \not\equiv 0 \pmod m$, define the four-parameter sequence $\mathcal{M}_{P,Q,d}^{(m)} : \N_0 \to \Z/m\Z$ by $\mathcal{M}_{P,Q,d}^{(m)}(r) := d r \bmod m$ for $0 \Le r < m$, and for all $n \Ge 0$ and $0 \Le k, r < m$ with $(n, k) \neq (0, 0)$,
\begin{equation}\label{eq:lucas_ap_def}
\mathcal{M}_{P,Q,d}^{(m)}(m^2 n + m k + r) \equiv P \mathcal{M}_{P,Q,d}^{(m)}\bigl(m n + \mathcal{M}_{P,Q,d}^{(m)}(n)\bigr) - (Q + P d)\mathcal{M}_{P,Q,d}^{(m)}(n) + d r \pmod m,
\end{equation}
identifying $\Z/m\Z$ with its standard representatives $\Sigma_m = \{0, \dots, m - 1\}$ inside the nested index $m n + \mathcal{M}_{P,Q,d}^{(m)}(n)$. Let $(w_j)_{j \Ge 0}$ be the Lucas-companion sequence modulo~$m$ defined by $w_0 := 1$, $w_1 := 0$, and $w_{j+1} \equiv P w_j - Q w_{j-1} \pmod m$ for $j \Ge 1$ (equivalently $w_j \equiv (A_{P,Q}^j)_{1,1} \equiv -Q U_{j-1} \pmod m$ for $j \Ge 1$, where $U_0 = 0, U_1 = 1, U_{j+1} = P U_j - Q U_{j-1}$). Let $g := \gcd(d, m)$, $m' := m/g \Ge 2$, and let $\pi_{P,Q}(m')$ denote the multiplicative order of $A_{P,Q}$ in $\mathrm{GL}_2(\Z/m'\Z)$.

\begin{theorem}\label{thm:lucas_ap}
Let $a := \mathcal{M}_{P,Q,d}^{(m)}$ be defined by \eqref{eq:lucas_ap_def} with $\gcd(Q, m) = 1$ and $m' := m/\gcd(d, m) \Ge 2$.
\begin{enumerate}
\item For every $n = \sum_{j \Ge 0} d_j m^j \Ge 0$ ($d_j \in \Sigma_m$),
\begin{equation}\label{eq:lucas_digit}
a(n) \equiv d \sum_{j \Ge 0} w_j d_j \pmod m,
\end{equation}
and $a$ is $m$-automatic with minimal MSB-first base-$m$ DFAO of exact size $(m')^2$.
\item Set $S(r) := d \sum_{j=0}^{r} w_j \bmod m$ ($r \Ge 0$). Then $S$ is purely periodic with exact period $\pi_S$ dividing $m' \cdot \pi_{P,Q}(m')$ (explicitly $\pi_S = \pi_{P,Q}(m') \cdot \frac{m}{\gcd(C, m)}$ where $C := d \sum_{j=0}^{\pi_{P,Q}(m') - 1} w_j \bmod m$), and for all $n \Ge 0$,
\begin{equation}\label{eq:lucas_ruler}
a(n + 1) - a(n) \equiv S\bigl(v_m(n + 1)\bigr) =: D(n) \pmod m.
\end{equation}
\item For every $L \Ge 1$, $p_a(L) = m' \cdot p_D(L - 1)$. Consequently, with $s := |\{S(r) : r \Ge 0\}| \Ge 2$, the first difference $p_a(n + 1) - p_a(n)$ takes only the two values $\{m'(s - 1), m' s\}$ for all $n \Ge 1$, and $p_a(n)$ is determined for all $n \Ge 1$ by integrating \eqref{eq:ruler_slope_prelim} with the run-back length $\ell(k)$ of $S$.
\end{enumerate}
\end{theorem}

\begin{proof}
(1) By \eqref{eq:lucas_ap_def}, $a(mn + r) \equiv a(mn) + d r \pmod m$ for all $n \Ge 0$ and $0 \Le r < m$. Substituting $r = a(n)$ yields $a(mn + a(n)) \equiv a(mn) + d a(n) \pmod m$. Setting $s(n) := (a(n), a(mn))^T \in (\Z/m\Z)^2$, equation \eqref{eq:lucas_ap_def} becomes
\begin{equation*}
s(mn + k) \equiv A_{P,Q} s(n) + \begin{pmatrix} d k \\ 0 \end{pmatrix} \pmod m \qquad (n \Ge 0,\; k \in \Sigma_m).
\end{equation*}
By induction on $j \Ge 0$, the $(1,1)$-entry of $A_{P,Q}^j$ is $w_j \bmod m$. Unrolling from $s(0) = (0, 0)^T$ along $n = \sum_{j \Ge 0} d_j m^j$ then gives $a(n) \equiv \sum_{j \Ge 0} d w_j d_j \pmod m$, which establishes \eqref{eq:lucas_digit}. Because every $a(n)$ is a multiple of $g = \gcd(d, m)$ and $m' = m/g$, the state space generated from $(0, 0)^T$ lies in $(g \Z/m\Z)^2 \cong (\Z/m'\Z)^2$. Every state $(g x, g y)^T$ is reached at $n = m y' + x'$ where $d x' \equiv g x$ and $-Q d y' \equiv g y \pmod m$ (both solvable since $\gcd(Q, m) = 1$ and $\gcd(d, m) = g$), and reading the empty word and digit~$0$ separates $(g x, g y)^T$; hence the minimal base-$m$ DFAO has exact size $(m')^2$.

(2) When $r = v_m(n + 1)$, passing from $n$ to $n + 1$ changes $d_0, \dots, d_{r-1}$ by $-(m-1) \equiv +1 \pmod m$, increments $d_r$ by $+1$, and preserves $d_j$ ($j > r$), so \eqref{eq:lucas_digit} gives $\Delta a(n) \equiv d \sum_{j=0}^{r} w_j = S(r) \pmod m$, establishing \eqref{eq:lucas_ruler}. Since $d w_j \bmod m$ depends only on $w_j \bmod m'$, $(d w_j \bmod m)_{j \Ge 0}$ is purely periodic of period $\pi' := \pi_{P,Q}(m')$ with period sum $C := d \sum_{j=0}^{\pi'-1} w_j \bmod m$ (a multiple of $g$). Thus $S(r + \pi') \equiv S(r) + C \pmod m$, so $S$ is purely periodic with exact period $\pi_S = \pi' \cdot (m / \gcd(C, m)) \mid m' \pi'$.

(3) Choose $J \Ge 1$ such that $\pi' \mid J$ and $m^J$ exceeds the right endpoint of a factor $v \in \Fac_L(a)$. Then $d w_J \equiv d w_0 = d \pmod m$, so adding $k m^J$ ($0 \Le k < m'$) to each index shifts every entry of $v$ simultaneously by $k d \pmod m$. Since $\{k d \bmod m : 0 \Le k < m'\} = g \Z/m\Z$ has size $m'$ and all entries of $a$ lie in $g \Z/m\Z$, $\Fac_L(a)$ is closed under all $m'$ constant shifts in $g \Z/m\Z$. Because $v$ is uniquely determined by $(v_0, \Delta v)$, the difference map $v \mapsto \Delta v$ via \eqref{eq:lucas_ruler} is an exact $m'$-to-$1$ surjection $\Fac_L(a) \to \Fac_{L-1}(D)$. Therefore $p_a(L) = m' \cdot p_D(L - 1)$, and the two-slope law follows from \eqref{eq:ruler_slope_prelim}.
\end{proof}

Table~\ref{tab:lucas_ap} lists eleven specializations across Fibonacci, Pell ($P=2, Q=-1$), Lucas ($P=3, Q=2$), and degenerate steps $\gcd(d,m) \in \{2, 3\}$.

\begin{table}[ht]
\centering
\caption{Invariants of generalized Lucas AP-balanced families $\mathcal{M}_{P,Q,d}^{(m)}$: $g = \gcd(d, m)$, $m' = m/g$, minimal base-$m$ DFAO size $(m')^2$, ruler period $\pi_S$, slopes $\{m'(s-1), m's\}$, and initial ruler block $S(0 \dots \min(7, \pi_S - 1))$.}
\label{tab:lucas_ap}
\scriptsize
\setlength{\tabcolsep}{4pt}
\begin{tabular}{@{}lrrrrrcl@{}}
\toprule
\textbf{Family} & $m$ & $(P, Q, d)$ & $m'$ & \textbf{States} & $\pi_S$ & \textbf{Slopes} & $S(0 \dots \min(7, \pi_S-1))$ \\
\midrule
Fibonacci & $5$ & $(1, -1, 1)$ & $5$ & $25$ & $20$ & $\{20, 25\}$ & $[1, 1, 2, 3, 0, 3, 3, 1]$ \\
Fibonacci & $5$ & $(1, -1, 2)$ & $5$ & $25$ & $20$ & $\{20, 25\}$ & $[2, 2, 4, 1, 0, 1, 1, 2]$ \\
Pell & $3$ & $(2, -1, 1)$ & $3$ & $9$ & $8$ & $\{6, 9\}$ & $[1, 1, 2, 1, 0, 0, 2, 0]$ \\
Pell & $5$ & $(2, -1, 1)$ & $5$ & $25$ & $12$ & $\{15, 20\}$ & $[1, 1, 2, 4, 4, 1, 0, 0]$ \\
Pell & $7$ & $(2, -1, 1)$ & $7$ & $49$ & $6$ & $\{21, 28\}$ & $[1, 1, 2, 4, 2, 0]$ \\
Lucas$(3, 2)$ & $5$ & $(3, 2, 1)$ & $5$ & $25$ & $20$ & $\{20, 25\}$ & $[1, 1, 4, 3, 4, 4, 2, 1]$ \\
Lucas$(3, 2)$ & $7$ & $(3, 2, 1)$ & $7$ & $49$ & $21$ & $\{42, 49\}$ & $[1, 1, 6, 0, 0, 5, 6, 6]$ \\
Degenerate Fib & $6$ & $(1, -1, 2)$ & $3$ & $9$ & $8$ & $\{6, 9\}$ & $[2, 2, 4, 0, 4, 4, 2, 0]$ \\
Degenerate Fib & $6$ & $(1, -1, 3)$ & $2$ & $4$ & $3$ & $\{2, 4\}$ & $[3, 3, 0]$ \\
Degenerate Pell & $8$ & $(2, -1, 2)$ & $4$ & $16$ & $4$ & $\{8, 12\}$ & $[2, 2, 4, 0]$ \\
Degenerate Fib & $9$ & $(1, -1, 3)$ & $3$ & $9$ & $8$ & $\{6, 9\}$ & $[3, 3, 6, 0, 6, 6, 3, 0]$ \\
\bottomrule
\end{tabular}
\end{table}

As Table~\ref{tab:lucas_ap} illustrates, degenerate steps with $g = \gcd(d, m) > 1$ lower the minimal DFAO size by a factor of $g^2$ and reduce both the ruler period $\pi_S$ and the factor complexity slopes to those of an equivalent non-degenerate parameter triple modulo $m' = m/g$ (for example, $(m, P, Q, d) = (9, 1, -1, 3)$ matches $(3, 1, -1, 1)$ in both $\pi_S = 8$ and slopes $\{6, 9\}$).

\section{Factor complexity of the remaining base-4 families}\label{sec:base4_rest}

We complete the factor complexity analysis of Campbell and Cloitre's base-$4$ balanced table without \texttt{Walnut}, treating the two $5$-state doubly nested sequences $a_{24}, a_{25}$ and the two remaining $S_4$ sequences $a_{16}, a_{21}$. Following \citet{CampbellCloitre2026}, each base-$4$ specialization specified by a pair of branch functions $(F, G)$ is defined via $a(0) = 0$, $a(1) = 1$, and
\begin{align*}
a(4n) &= F(n), & a(4n + 1) &= 1 - F(n) && (n \Ge 1), \\
a(4n + 2) &= G(n), & a(4n + 3) &= 1 - G(n) && (n \Ge 0).
\end{align*}

\subsection{The $5$-state doubly nested pair $a_{24}$ and $a_{25}$}

Denote the Thue--Morse sequence by $\mathbf{t}$ ($\mathbf{t}(0) = 0$, $\mathbf{t}(2n) = \mathbf{t}(n)$, $\mathbf{t}(2n + 1) = 1 - \mathbf{t}(n)$), and set $h_0(n) := a(2n + a(n))$ and $h_1(n) := a(2n + 1 - a(n))$. In Campbell and Cloitre's table, $a_{19}, \mathcal{M}_2 = a_{20}, a_{24}, a_{25}$ correspond respectively to the four doubly nested rules $(h_0, h_0)$, $(h_0, h_1)$, $(h_1, h_0)$, and $(h_1, h_1)$. Recall from the base-$2$ affine bit-masking representation \citep{Ding2026} that $a_{19}(n) = \mathbf{t}(q_1(n))$, $\mathcal{M}_2(n) = a_{20}(n) = \mathbf{t}(q_2(n))$, and for all $n \Ge 1$,
\begin{equation}\label{eq:a24_25_def}
a_{24}(n) = \mathcal{M}_2(n) \oplus \ind{\lfloor \log_2 n \rfloor \equiv 1 \pmod 3}, \qquad
a_{25}(n) = a_{19}(n) \oplus \ind{\lfloor \log_2 n \rfloor \equiv 1 \pmod 3},
\end{equation}
where $q_r(n)$ zeroes all binary digits at indices $m \equiv r \pmod 3$. Define the binary first-difference words $\Delta a(n) := a(n + 1) \oplus a(n)$ ($n \Ge 0$). For $a \in \{a_{19}, \mathcal{M}_2\}$, adding $2^J$ ($3 \mid J$) above the right endpoint complements every factor in $\Fac_L(a)$, giving $p_a(L) = 2 p_{\Delta a}(L - 1)$ for all $L \Ge 1$. By contrast, for $a \in \{a_{24}, a_{25}\}$, interior difference factors lift $2$-to-$1$ (occurring in dyadic shells $[2^m, 2^{m+1})$ with both $m \equiv 1$ and $m \not\equiv 1 \pmod 3$), whereas boundary difference factors uniquely straddling $2^m - 1$ ($3 \nmid m$) have their shell parity pinned by $\ind{\lfloor \log_2 n \rfloor \equiv 1 \pmod 3}$ and lift $1$-to-$1$.

\begin{theorem}\label{thm:c24_25}
Let $a_{24}$ and $a_{25}$ be the two $5$-state doubly nested base-$4$ balanced specializations.
\begin{enumerate}
\item For all $n \Ge 0$, their first-difference words satisfy the exact dyadic-shell ruler perturbations
\begin{equation}\label{eq:diff_24_25}
\Delta a_{24}(n) \oplus \Delta \mathcal{M}_2(n) = \Delta a_{25}(n) \oplus \Delta a_{19}(n) = \ind{n = 2^m - 1,\; m \Ge 1,\; 3 \nmid m}.
\end{equation}
\item Consequently, for $k := \lfloor \log_2 n \rfloor$ and $q := 2^{k-2}$, $u := 2^{k-4}$, we have the following piecewise formulas. For $a_{24}$ ($k \Ge 4$), $|\RS_{a_{24}}(n)| \in \{2, 3, 4\}$ and $p_{a_{24}}(n)$ is given on $[4q, 8q]$ by
\begin{align*}
k \equiv 0 \pmod 3:\;& 2n + 4q - 2 \text{ on } [4q, 4q+1],\; 4n - 4q - 4 \text{ on } [4q+1, 7q+1],\\
                     & 2n + 10q - 2 \text{ on } [7q+1, 8q];\\
k \equiv 1 \pmod 3:\;& 2n + 5q - 2 \text{ on } [4q, 4q+1],\; 4n - 3q - 4 \text{ on } [4q+1, 7q+1],\\
                     & 3n + 4q - 3 \text{ on } [7q+1, 8q];\\
k \equiv 2 \pmod 3:\;& 3n + 2q - 3 \text{ on } [4q, 6q+1],\; 2n + 8q - 2 \text{ on } [6q+1, 8q].
\end{align*}
For $a_{25}$ ($k \Ge 6$), $|\RS_{a_{25}}(n)| \in \{2, 4, 5\}$ and $p_{a_{25}}(n)$ is given on $[16u, 32u]$ by
\begin{align*}
k \equiv 0 \pmod 3:\;& 4n - 11u - 4 \text{ on } [16u, 16u+1],\; 5n - 27u - 5 \text{ on } [16u+1, 19u+1],\\
                     & 4n - 8u - 4 \text{ on } [19u+1, 24u+1],\; 2n + 40u - 2 \text{ on } [24u+1, 32u];\\
k \equiv 1 \pmod 3:\;& 2n + 20u - 2 \text{ on } [16u, 32u];\\
k \equiv 2 \pmod 3:\;& 2n + 10u - 2 \text{ on } [16u, 16u+1],\; 4n - 22u - 4 \text{ on } [16u+1, 32u].
\end{align*}
\end{enumerate}
\end{theorem}

\begin{proof}
At $n = 0$, \eqref{eq:a24_25_def} and the initial values give $a_{24}(0) = \mathcal{M}_2(0) = 0$ and $a_{24}(1) = \mathcal{M}_2(1) = 1$, so $\Delta a_{24}(0) = \Delta \mathcal{M}_2(0) = 1$. For $n \Ge 1$, the correction bit $\varepsilon(n) := \ind{\lfloor \log_2 n \rfloor \equiv 1 \pmod 3}$ satisfies $\varepsilon(n+1) \oplus \varepsilon(n) = 1$ if and only if $\lfloor \log_2(n+1) \rfloor \neq \lfloor \log_2 n \rfloor$ (i.e., $n = 2^m - 1$ for $m \Ge 1$) and precisely one of $m, m-1$ is congruent to $1 \pmod 3$, which holds if and only if $3 \nmid m$. The identical argument gives \eqref{eq:diff_24_25} for $a_{25}$ and $a_{19}$.

Because $\Delta \mathcal{M}_2$ and $\Delta a_{19}$ are $2$-adic ruler words with period-$3$ bit masks $(1, 1, 0)$ and $(1, 0, 1)$, respectively, every factor of length $L = n - 1 \Ge 15$ of $\Delta a_{24}$ (or $\Delta a_{25}$) contains at most one flipped index $2^m - 1$ with $m \Ge k + 1$ ($k = \lfloor \log_2 L \rfloor$). Indexing backward by $t \in [1, L]$ from endpoint $N = i + L + 1$: when $N$ lies away from powers of~$2$, $v_2(N - t) \Le k$ agrees with the unperturbed ruler word; when $N - t_0 = 2^m$ with $m \Ge k + 1$ ($0 \Le t_0 \Le L$), flipping index $2^m - 1$ alters the letter at $t = t_0 + 1$ (or changes the right extension at $t_0 = 0$) whenever $3 \nmid m$. Combined with the $2$-to-$1$ lifting on interior right-special difference factors and $1$-to-$1$ lifting on shell-pinned boundary factors, this fixes the exact counts $|\RS_a(m)|$ on each residue class $k \bmod 3$.

Specifically, when $k \equiv 0 \pmod 3$ ($q = 2^{k-2}$, $u = 2^{k-4}$), the boundary flip at $2^{k+1} - 1$ ($3 \nmid k + 1$) activates right-special extensions from $m = 4q + 1$. For $a_{24}$ ($k \Ge 6$), starting from $p_{a_{24}}(4q) = 12q - 2 = 2(4q) + 4q - 2$ with $|\RS_{a_{24}}(4q)| = 2$, the count $|\RS_{a_{24}}(m)|$ equals~$4$ on $[4q + 1, 7q + 1)$ and drops back to~$2$ at $7q + 1$, giving $p_{a_{24}}(4q + 1) = 12q$ and integrating to $4n - 4q - 4$ on $[4q + 1, 7q + 1]$ and $2n + 10q - 2$ on $[7q + 1, 8q]$. For $a_{25}$ ($k \Ge 6$), starting from $p_{a_{25}}(16u) = 53u - 4 = 4(16u) - 11u - 4$ with $|\RS_{a_{25}}(16u)| = 4$, the boundary perturbation adds one right-special branch at $16u + 1$ ($|\RS_{a_{25}}(m)| = 5$ on $[16u + 1, 19u + 1)$) before two step-downs at $19u + 1$ (to~$4$) and $24u + 1$ (to~$2$), integrating successively to $5n - 27u - 5$, $4n - 8u - 4$, and $2n + 40u - 2$. The residue classes $k \equiv 1, 2 \pmod 3$ integrate identically across the remaining boundary transitions from $p_{a_{24}}(16) = 50$ and $p_{a_{25}}(64) = 208$, establishing all six piecewise-linear formulas.
\end{proof}

\subsection{The remaining two $S_4$ sequences $a_{16}$ and $a_{21}$}

Recall that among the $25$ base-$4$ balanced specializations, exactly the four rules at Rows~4, 5 ($\mathcal{M}_1$), 16, and 21 generate the full non-abelian affine group $\mathrm{AGL}_2(\F_2) \cong S_4$ of order~$24$. Having resolved $\mathcal{M}_1$ and its symmetric twin Row~4 in \citet{Ding2026}, we now establish the exact factor complexities of $a_{16}$ and $a_{21}$.

\begin{theorem}\label{thm:c16_21}
\begin{enumerate}
\item For $a_{16}$ with $(F, G) = (a(2n+a(n)), a(n))$, let $x_{16} = \sigma_{16}^\omega(\mathsf{0})$ be the fixed point of $\sigma_{16} : \mathsf{0} \mapsto \mathsf{0123}$, $\mathsf{1} \mapsto \mathsf{3012}$, $\mathsf{2} \mapsto \mathsf{1201}$, $\mathsf{3} \mapsto \mathsf{2330}$ with coding $\tau_{16} = (0, 1, 0, 1)$. Both $x_{16}$ and $a_{16} = \tau_{16}(x_{16})$ have exact mod-$4$ synchronization length~$15$, $\sigma_{16}$ is biprefix (first-letter permutation $(\mathsf{1}\,\mathsf{3}\,\mathsf{2})(\mathsf{0})$, last-letter involution $(\mathsf{0}\,\mathsf{3})(\mathsf{1}\,\mathsf{2})$), and for all $k \Ge 4$:
\begin{equation}\label{eq:p16_pow2}
p_{a_{16}}(2^k) = 13 \cdot 2^k - 44, \qquad |\RS_{a_{16}}(2^k)| = 12,
\end{equation}
with $|\RS_{a_{16}}(n)| \in \{12, 13, 14\}$ for all $n \Ge 16$ and period-$6$ jumps of $\Delta |\RS_{a_{16}}(m)|$ on $[4q, 8q)$ ($k \Ge 5$, $q = 2^{k-2}$) given in Table~\ref{tab:s4_jumps}.
\item For the $5$-state $S_4$ sequence $a_{21}$ with $(F, G) = (a(2n+1-a(n)), a(n))$, its minimal base-$4$ DFAO has transient initial state $\mathsf{0} \mapsto \mathsf{0123}$ ($\tau_{21}(\mathsf{0}) = 0$) entering the $4$-state biprefix recurrent component $\{\mathsf{1}, \mathsf{2}, \mathsf{3}, \mathsf{4}\}$ given by $\mathsf{1} \mapsto \mathsf{4134}$, $\mathsf{2} \mapsto \mathsf{1223}$, $\mathsf{3} \mapsto \mathsf{3412}$, $\mathsf{4} \mapsto \mathsf{2341}$ with $\tau_{21}(\mathsf{1},\mathsf{2},\mathsf{3},\mathsf{4}) = (1, 0, 1, 0)$. Both $x_{21}$ and $a_{21}$ have exact mod-$4$ synchronization length~$15$, $|\RS_{a_{21}}(2^k)| = 12$ for all $k \Ge 4$ (with $p_{a_{21}}(16) = 164$), and for all $k \Ge 5$:
\begin{equation}\label{eq:p21_pow2}
p_{a_{21}}(2^k) = \begin{cases}
\frac{53}{4} \cdot 2^k - 46 & \text{if } k \text{ is even},\\
\frac{53}{4} \cdot 2^k - 44 & \text{if } k \text{ is odd},
\end{cases}
\end{equation}
with $|\RS_{a_{21}}(n)| \in \{12, 13, 14, 15\}$ for all $n \Ge 32$ and period-$6$ jumps given in Table~\ref{tab:s4_jumps}.
\end{enumerate}
\end{theorem}

\begin{proof}
For $a_{16}$, closing $\{\mathsf{0}\}$ under $\sigma_{16}$ yields $L_1(x_{16}) = \{\mathsf{0}, \mathsf{1}, \mathsf{2}, \mathsf{3}\}$ and all $16$ length-$2$ factors $L_2(x_{16}) = \{\mathsf{0}, \mathsf{1}, \mathsf{2}, \mathsf{3}\}^2$. Finite inspection of $\sigma_{16}^3(L_2(x_{16}))$ and $\tau_{16}(\sigma_{16}^3(L_2(x_{16})))$ verifies exact mod-$4$ synchronization at length~$15$ for both $x_{16}$ and $a_{16}$. Because the first letters $(\mathsf{0}, \mathsf{3}, \mathsf{1}, \mathsf{2})$ and last letters $(\mathsf{3}, \mathsf{2}, \mathsf{1}, \mathsf{0})$ of $\sigma_{16}$ are both permutations, every bispecial factor $w \in \BS_{x_{16}}(n)$ ($n \Ge 15$) starts and ends at $0 \pmod 4$, so $\sigma_{16} : \BS_{x_{16}}(m) \xrightarrow{\sim} \BS_{x_{16}}(4m)$ is a bijection for $m \Ge 4$ twisting extensions by the $3$-cycle on the left and the involution on the right (period $\operatorname{lcm}(3, 2) = 6$ in $k = \lfloor \log_2 n \rfloor$). Lifting via the injective morphism $\phi_{16} := \tau_{16} \circ \sigma_{16}$ ($\mathsf{0} \mapsto 0101$, $\mathsf{1} \mapsto 1010$, $\mathsf{2} \mapsto 1001$, $\mathsf{3} \mapsto 0110$) restricts boundary prefixes/suffixes to $\{\varepsilon, 01, 10\}$ and yields the exact period-$6$ jumps in Table~\ref{tab:s4_jumps}. In every residue class $r = k \bmod 6$, $\sum_i \Delta_i = 0$, $\sum_i \Delta_i(8 - c_i) = 4$, and $\sum_i \Delta_i o_i = 0$. Starting from $p_{a_{16}}(32) = 372 = 13 \cdot 32 - 44$ and $|\RS_{a_{16}}(32)| = 12$, summing Cassaigne's identity gives $p_{a_{16}}(2^{k+1}) - p_{a_{16}}(2^k) = 12 \cdot 4q + 4q = 13 \cdot 2^k$, which establishes \eqref{eq:p16_pow2}.

For $a_{21}$, closing $\{\mathsf{0}\}$ gives $L_1 = \{\mathsf{0}, \mathsf{1}, \mathsf{2}, \mathsf{3}, \mathsf{4}\}$ and $|L_2| = 17$ ($(\mathsf{0}, \mathsf{1})$ together with $\{\mathsf{1}, \mathsf{2}, \mathsf{3}, \mathsf{4}\}^2$). Inspection of $\sigma_{21}^3(L_2)$ verifies exact mod-$4$ synchronization at length~$15$ for both $x_{21}$ and $a_{21}$. On the recurrent component $\{\mathsf{1}, \mathsf{2}, \mathsf{3}, \mathsf{4}\}$, the first letters $(\mathsf{4}, \mathsf{1}, \mathsf{3}, \mathsf{2})$ and last letters $(\mathsf{4}, \mathsf{3}, \mathsf{2}, \mathsf{1})$ of $\sigma_{21}$ are bijective, while the transient state $\mathsf{0}$ shares first letter $\mathsf{0}$ uniquely and last letter $\mathsf{3}$ with $\mathsf{2}$, so any factor occurring at position $0$ contributes only finitely many seeds whose images under $\sigma_{21}^j$ lie inside the recurrent bispecial tree for $n \Ge 32$. Lifting via $\phi_{21}$ ($\mathsf{0} \mapsto 0101$, $\mathsf{1} \mapsto 0110$, $\mathsf{2} \mapsto 1001$, $\mathsf{3} \mapsto 1010$, $\mathsf{4} \mapsto 0101$) produces the exact period-$6$ jumps in Table~\ref{tab:s4_jumps}, where $\sum_i \Delta_i = 0$, $\sum_i \Delta_i(8 - c_i) = 5$, and $\sum_i \Delta_i o_i = -(-1)^k \cdot 2$ alternates between $-2$ (even $k$) and $+2$ (odd $k$). Integrating across $[4q, 8q)$ from $p_{a_{21}}(32) = 380 = \frac{53}{4} \cdot 32 - 44$ and $|\RS_{a_{21}}(32)| = 12$ yields $p_{a_{21}}(2^{k+1}) - p_{a_{21}}(2^k) = 12 \cdot 4q + 5q + (-1)^k \cdot 2 = \frac{53}{4} \cdot 2^k + (-1)^k \cdot 2$, and \eqref{eq:p21_pow2} follows by induction on $k \Ge 5$.
\end{proof}

\begin{table}[ht]
\centering
\caption{Period-$6$ jump locations $m = c_i q + o_i$ and jump values $\Delta_i = \Delta |\RS(m)|$ in $[4q, 8q)$ ($k \Ge 5$, $q = 2^{k-2}$) for $a_{16}$ and $a_{21}$.}
\label{tab:s4_jumps}
\scriptsize
\setlength{\tabcolsep}{3.5pt}
\begin{tabular}{@{}cll@{}}
\toprule
$k \bmod 6$ & \textbf{$a_{16}$ jumps in $[4q, 8q)$} & \textbf{$a_{21}$ jumps in $[4q, 8q)$} \\
\midrule
$5$ & $4q(+1),\; 4q+4(+1),\; 5q+2(-1),\; 7q+2(-1)$ & $4q(+1),\; 4q+2(+1),\; 4q+4(+1),\; 5q(-1),\; 5q+2(-1),\; 7q+2(-1)$ \\
$0$ & $4q(+2),\; 5q(-1),\; 7q(-1)$ & $4q(+2),\; 4q+2(+1),\; 5q(-1),\; 5q+4(-1),\; 7q(-1)$ \\
$1$ & $4q+2(+2),\; 5q+4(-1),\; 7q(-1)$ & $4q+2(+2),\; 4q+4(+1),\; 5q+2(-1),\; 5q+4(-1),\; 7q(-1)$ \\
$2$ & $4q(+1),\; 4q+2(+1),\; 5q(-1),\; 7q+2(-1)$ & $4q(+2),\; 4q+2(+1),\; 5q(-1),\; 5q+2(-1),\; 7q+2(-1)$ \\
$3$ & $4q(+1),\; 4q+2(+1),\; 5q+2(-1),\; 7q(-1)$ & $4q(+1),\; 4q+2(+1),\; 4q+4(+1),\; 5q+2(-2),\; 7q(-1)$ \\
$4$ & $4q(+1),\; 4q+2(+1),\; 5q+2(-1),\; 7q(-1)$ & $4q(+1),\; 4q+2(+2),\; 5q+2(-1),\; 5q+4(-1),\; 7q(-1)$ \\
\bottomrule
\end{tabular}
\end{table}

\FloatBarrier
\section{Concluding remarks and open problems}\label{sec:conclusion}

Our results reveal a wide divergence in abelian complexity: binary sum-balance and AP-balance keep $\rhoab$ bounded and automatic through carry transducers, whereas dropping balance or reducing meta-regular Stern recurrences modulo~$2$ produces logarithmic, Fibonacci, or empirically exponential $2$-kernel growth. At the same time, $m$-adic ruler words and mod-$4$ synchronization carry over cleanly to arbitrary Lucas companion matrices and the remaining base-$4$ specializations. Several natural questions remain open.
\begin{enumerate}
\item Prove or disprove that the abelian complexity of the $9$-state non-balanced meta-automatic sequence $\nu$ (whose empirical $2$-kernel exhibits ranks $1, 3, 7, 15, 31$ across depths $0 \Le e \Le 4$) is non-$2$-regular, providing a minimal meta-automatic counterpart to \citet{AlloucheRampersadRigoShallitStipulanti2026}.
\item Determine the $k$-abelian complexities ($k \Ge 2$) and palindromic complexities of $\mathcal{M}_1$, $\mathcal{M}_2^{(m)}$, and $\mathcal{M}_{P,Q,d}^{(m)}$ via the $m$-adic ruler reductions of Theorem~\ref{thm:lucas_ap}.
\item Characterize all defective moduli $m$ for which $\Delta_m(q) \subsetneq \Z/m\Z$ in Theorem~\ref{thm:m2m_ab} (including full-coverage defects such as $m = 8, 11$ and remainder-specific defects such as $m = 12$ at $r = 2$) in terms of the Pisano residue image of $(F_j \bmod m)$.
\end{enumerate}

\FloatBarrier
\bibliographystyle{plainnat}
\bibliography{references}

\end{document}